\documentclass[11pt]{amsart}
\usepackage[T1]{fontenc}
\usepackage{lmodern}
\usepackage{amsmath,amssymb,amsthm,mathtools}
\usepackage{tikz-cd}
\usepackage[margin=26mm]{geometry}
\usepackage{microtype}
\usepackage[hidelinks]{hyperref}
\newtheorem{theorem}{Theorem}
\newtheorem{lemma}{Lemma}[section]
\newtheorem{proposition}[lemma]{Proposition}
\newtheorem{corollary}[lemma]{Corollary}
\theoremstyle{definition}
\newtheorem{definition}[lemma]{Definition}
\theoremstyle{remark}
\newtheorem{remark}[lemma]{Remark}
\newcommand{\A}{\mathbb A}
\newcommand{\PP}{\mathbb P}
\newcommand{\C}{\mathbb C}
\newcommand{\OO}{\mathcal O}
\newcommand{\Gr}{\operatorname{Gr}}
\newcommand{\Hom}{\operatorname{Hom}}
\newcommand{\rk}{\operatorname{rk}}
\newcommand{\im}{\operatorname{im}}
\newcommand{\id}{\operatorname{id}}
\newcommand{\diff}{\mathrm d}

\newcommand{\pr}{\operatorname{pr}}
\newcommand{\spanof}{\operatorname{span}}
\newcommand{\Ram}{R_{\pi}}

\title{Algebraic ellipticity of Gushel--Mukai fourfolds
and Verra-type varieties}
\author{Mikhail Zaidenberg}
\address{Univ. Grenoble Alpes, CNRS, IF,
38000 Grenoble, France}
\email{mikhail.zaidenberg@gmail.com}
\date{}
\expandafter\providecommand\csname subjclassname@2020\endcsname{2020 Mathematics Subject Classification}
\begin{document}

\begin{abstract}
We prove algebraic ellipticity of every smooth double cover of
$\PP^m\times\PP^n$, $m,n\geq1$, branched in bidegree $(2,2)$,
and of a general ordinary Gushel--Mukai fourfold. Both proofs use
sprays on quadric fibrations. Of particular interest are the classical 
Verra fourfolds and the ordinary Gushel--Mukai fourfolds. It is known that
a very general complex fourfold in each family is irrational.
\end{abstract}
\maketitle
\section{Introduction}\label{sec:intro}

Throughout the paper, $\Bbbk$ denotes an algebraically closed field
of characteristic zero. When discussing very general members of
algebraic families, we assume in addition that $\Bbbk$ is uncountable.

Gromov introduced algebraic ellipticity in \cite{Gro89}; see  \cite{Zai25}
for a survey.
Recall that a spray over a smooth variety $X$ is a vector bundle
$p:E\to X$ together with a morphism $s:E\to X$ such that
$s(0_x)=x$ for every $x\in X$. The spray dominates at $x$ if
\[
  (\diff s)_{0_x}(T_{0_x}E_x)=T_xX.
\]
Write $s_x=s|_{E_x}$. We call $(\diff s_x)_a$ the \emph{vertical
differential} of $s$ at $a\in E_x$. The variety $X$ is algebraically
elliptic if it admits a spray dominating at every point.
A local spray over an open subset $U\subset X$ is defined similarly,
with $p:E\to U$ and $s:E\to X$. Its values need not lie in $U$.
Given a morphism $q:X\to S$, a spray is \emph{relative to $q$}
if $q(s(a))=q(p(a))$ for every $a\in E$.

By a \emph{Verra-type variety} we mean a smooth double cover
\[
  \pi:X\longrightarrow Y=\PP^m\times\PP^n,\qquad m,n\geq1,
\]
branched along a smooth divisor $B$ of bidegree $(2,2)$.
The case $m=n=2$ gives the classical Verra fourfolds. 
Our first main result is the following theorem.

\begin{theorem}\label{thm:verra}
Every Verra-type variety is algebraically elliptic.
\end{theorem}

\begin{remark}
If one of $m,n$ is zero and the other is positive, then $X$ is a
smooth quadric, whose algebraic ellipticity is well known.
\end{remark}

Let $V_5$ be a vector space of dimension five. An ordinary
Gushel--Mukai (GM) fourfold is a smooth fourfold of the form
\[
 X=\Gr(2,V_5)\cap H\cap Q\subset\PP(\textstyle\bigwedge^2V_5),
\]
where $H$ is a Pl\"ucker hyperplane and $Q$ is a quadric
\cite{DK18}. 

\begin{theorem}\label{thm:gm}
A general ordinary Gushel--Mukai fourfold is algebraically elliptic.
\end{theorem}

Every algebraically elliptic variety is unirational. Gromov asked
whether the converse holds for smooth complete varieties
(see \cite[Remark~1.9(2)]{AKZ24}). By Banecki's theorem
\cite[Theorem~1.8 and Observation~1.6]{Ban24}, every smooth projective
retract rational variety is algebraically elliptic. In particular,
this holds for every smooth projective stably rational variety,
since stable rationality implies retract rationality.

Theorems~\ref{thm:verra} and~\ref{thm:gm} provide further evidence
in favor of a positive answer to Gromov's question.
In fact, all Verra-type varieties and all smooth ordinary GM fourfolds
admit unirational parametrizations of degree two. For ordinary GM
fourfolds, see Debarre, Iliev and Manivel \cite[Proposition~3.1]{DIM}.
For a Verra-type variety $X$, let $p_i=\pr_i\circ\pi$ for $i=1,2$.
A general fiber $Q$ of $p_2$ is a smooth rational quadric, and
$p_1|_Q:Q\to\PP^m$ is a double cover. The quadric fibration
$X\times_{\PP^m}Q\to Q$ admits the diagonal section $z\mapsto(z,z)$. Its total space is
therefore rational, and the natural projection to $X$ has degree two.

By a result of Arzhantsev, Kaliman and the author
\cite[Corollary~1.8]{AKZ24}, a complete variety $X$ of dimension $d$
is unirational if and only if it admits a surjective morphism
$\A^{d+1}\to X$. If $X$ is smooth and algebraically elliptic,
Kusakabe's theorem \cite[Theorem~1.2]{Kus22} gives such a morphism
even without the completeness assumption. Moreover, it can be chosen
to be \emph{strongly dominating}, that is, every point of $X$ has a
preimage at which the differential is surjective. The proofs of
\cite[Observation~1.6]{Ban24} and \cite[Theorem~1.2]{Kus22} are
algebraic and apply over $\Bbbk$.

Over $\C$, for
complete $X$, one can replace $\A^{d+1}$ by $\A^d$ in both assertions
by \cite[Corollary~1.8]{AKZ24} and Forstneri\v{c}'s theorem
\cite[Theorem~1.6]{For17}, respectively. In this case strong
domination means that every point has an \'etale preimage.

For the next two paragraphs we work over $\C$. The irrationality
results mentioned in the abstract are due to Gu\'er\'e
\cite[Corollary~28]{Guere}
for Verra fourfolds and to Benedetti, Manivel and Perrin
\cite[Theorem~4]{BMP26} for GM fourfolds. It is unknown whether 
very general fourfolds in these families are stably irrational. However,
Bini, G.~Kapustka and M.~Kapustka
\cite{BKK} showed that stable irrationality of a very general Verra
fourfold would imply stable irrationality of a very general smooth
GM fourfold.

In the classical case $m=n=2$, the branching divisor $B$ of a Verra fourfold is a
hypersurface of bidegree $(2,2)$ in $\PP^2\times\PP^2$.
According to a theorem of B\"{o}hning
and Graf von Bothmer \cite[Theorem~1.1]{BB18},
a very general such hypersurface is a stably irrational Fano threefold.
In \cite{Zai26} we established algebraic ellipticity of
a general such Fano threefold $B$. The proof of Theorem~\ref{thm:verra} is
independent of this last result.


In the proofs we use two established facts. First, on a smooth complete variety a
local spray can be extended to a global spray after shrinking its base
around a prescribed point, with the two sprays identified over the
smaller open set by a vector bundle isomorphism
\cite[\S3.5.B]{Gro89}, \cite[Proposition~2.1]{KZ25}.
Second, by Gromov's localization principle and the equivalence of
ellipticity and subellipticity, a smooth variety admitting a local
dominating spray at each point is algebraically elliptic
\cite[Corollary~2.2]{KZ25}, \cite[Theorem~1.1]{KZ24}.

The content of the paper is as follows. 
In Section~\ref{sec:2} we introduce the return construction
(see Lemma~\ref{lem:return}). It allows us to use non-dominating
sprays to construct dominating ones. In Section~\ref{sec:quadrics}
we supply such returns on quadric fibers.

For a Verra-type variety $X$ with a double cover 
$\pi:X\longrightarrow \PP^m\times\PP^n$, 
the projections $p_1=\pr_1\circ\pi:X\to\PP^m$
and $p_2=\pr_2\circ\pi:X\to\PP^n$ are quadric fibrations. Away from the
ramification divisor their vertical tangent spaces are complementary.
At a ramification point, at least one projection is smooth. We move
along its fiber to an unramified point, use the other projection
there and return along the first fiber. In this way we obtain
a local spray of rank $m+n$ dominating at the original point
(Section~\ref{sec:verra}).

In Section~\ref{sec:rationality} we determine when $p_1$ has a
rational section for a very general branch divisor. If
$n\geq\binom{m+1}{2}$, then $p_1$ has a regular section for every
smooth member and $X$ is rational. Below this bound, a very general
member has no rational section of $p_1$. The analogous statements
hold for $p_2$ with $m$ and $n$ interchanged.

For a Gushel--Mukai fourfold, the conic fibration is defined on the
projectivized Gushel bundle over $X$. In Section~\ref{sec:GM}
we show how to obtain local sprays on $X$ from this fibration.
At a general point $x$ the tangent directions of the corresponding
conics form a twisted cubic in $\PP(T_xX)$. Four independent directions suffice to construct a
local dominating spray (Section~\ref{sec:tangent}).
In Section~\ref{sec:connected} we join any fixed point of $X$
to a general point by two smooth conics of this family and transport
domination back along the chain. For comparison,
Watanabe \cite[Theorem~5.4]{Wat11} joins two
general points of a Mukai fourfold of Picard number one by four lines.

The two proofs use different consequences of the same Lemma~\ref{lem:return}.
For a Verra-type variety, the return supplies all the tangent
directions along a quadric fiber, so it suffices to obtain the
directions transverse to that fiber at the unramified point.
For a GM fourfold, we start with a spray already dominating at
the endpoint of the chain and preserve domination at each return.
These are the two cases of Corollary~\ref{cor:transport} below.

\section{A general returning-spray principle}\label{sec:2}

The following lemma provides a method for transporting local sprays
from one point to another without decreasing the rank of their
vertical differentials.

\begin{lemma}\label{lem:return}
Let $X$ be a smooth variety, $x\in X$, and $U\subset X$ an affine
open neighborhood of $x$. Suppose we are given the following data.
\begin{enumerate}
\item[$(i)$] A morphism $F:U\times\A^m\to X$;
\item[$(ii)$] a global spray $r:E\to X$ on a vector bundle $p:E\to X$
of rank $k$;
\item[$(iii)$] a morphism $\beta:U\to E$ such that
$p\circ\beta=f$, where $f(y)=F(y,0)$,  and $r\circ\beta=j$, where $j:U\hookrightarrow X$
is the inclusion.
\end{enumerate}
We call $\beta$ a \emph{returning section} 
over $f$ for the spray $r$
and $\beta(y)\in E_{f(y)}$ the \emph{returning parameter} at $y$.
Set $x'=f(x)$, $b=\beta(x)$, and
\[
 F_x(t)=F(x,t),\qquad L'=\im(\diff F_x)_0\subset T_{x'}X.
\]
Then there exists a local spray $s:U\times\A^{m+k}\to X$ whose
restriction $s_x(t,\lambda)=s(x,t,\lambda)$ satisfies
\begin{equation}\label{eq:image}
 \im(\diff s_x)_0
 =(\diff r)_b\bigl((\diff p)_b^{-1}(L')\bigr).
\end{equation}
In particular, $\rk(\diff s_x)_0\geq\dim L'$.
If $L'=T_{x'}X$, then $s$ dominates at $x$.
\end{lemma}

\begin{remark}
In the following commutative diagram, $i(y)=(y,0)$ and the
composition $r\circ\beta$ of the two left vertical arrows is the inclusion $j:U\hookrightarrow X$:
\[
\begin{tikzcd}[row sep=2.2em,column sep=3.8em]
U \arrow[r,hook,"i"] \arrow[d,"\beta"'] \arrow[dr,"f"]
 & U\times\A^m \arrow[d,"F"]\\
E \arrow[r,"p"'] \arrow[d,"r"'] & X\\
X &
\end{tikzcd}
\]
By assumption~(iii), for every $y\in U$ we have
\[
 p(\beta(y))=f(y),\qquad r(\beta(y))=y.
\]
Thus the spray $r$ provides a way of returning from $f(y)$ to $y$.
Indeed, the morphism
\[
 \A^1\longrightarrow X,\qquad
 \tau\longmapsto r(\tau\beta(y))
\]
takes $0$ to $f(y)$ and $1$ to $y$.
\end{remark}

\begin{proof}[Proof of Lemma~\ref{lem:return}]
Consider the pullback vector bundle
$\mathcal E=F^*E$ on $U\times\A^m$. The morphism $\beta$ is a section
of $i^*\mathcal E=f^*E$, where $i:U\hookrightarrow U\times\A^m$ is the zero section.
Since $U\times\A^m$ is affine, the restriction map
\[
 \Gamma(U\times\A^m,\mathcal E)\longrightarrow\Gamma(U,i^*\mathcal E)
\]
is surjective. Thus $\beta$ extends to a section $\widetilde\beta$
of $\mathcal E$. Again by affineness, we can choose global sections
$\sigma_1,\ldots,\sigma_k$ of $\mathcal E$ whose values at $(x,0)$
form a basis of the fiber
\[
 \mathcal E_{(x,0)}=E_{x'}.
\]
Let $\pi_2:F^*E\to E$ denote the second projection of the fiber
product $F^*E=(U\times\A^m)\times_X E$. Set
\[
 \Phi(y,t,\lambda)=
 \pi_2\left(\widetilde\beta(y,t)+
       \sum_{a=1}^k\lambda_a\sigma_a(y,t)\right),
 \qquad s=r\circ\Phi.
\]
The map $s$ is regular on all of $U\times\A^{m+k}$ and
$s(y,0,0)=r(\beta(y))=y$. Set $\Phi_x(t,\lambda)=\Phi(x,t,\lambda)$.
Since $p\circ\Phi_x(t,\lambda)=F_x(t)$, the image of
$(\diff\Phi_x)_0$ maps onto $L'$ under $(\diff p)_b$. It contains
$\ker(\diff p)_b=T_bE_{x'}$, since the derivatives with respect
to the $\lambda_a$ form a basis of this space. Thus
\[
 \im(\diff\Phi_x)_0=(\diff p)_b^{-1}(L').
\]
Applying $(\diff r)_b$ gives \eqref{eq:image}.

Since $r\circ\beta=j$, we have
$(\diff r)_b\circ(\diff\beta)_x=\id_{T_xX}$. Thus $(\diff r)_b$
is surjective and its kernel has dimension $k$. The space
$(\diff p)_b^{-1}(L')$ has dimension $k+\dim L'$, so its image
under $(\diff r)_b$ has dimension at least $\dim L'$.
\end{proof}

\begin{remark}\label{rem:rank}
Set $L=(\diff r)_b(\ker(\diff p)_b)$. For $v\in T_{x'}X$, choose
$\widetilde v\in T_bE$ with $(\diff p)_b(\widetilde v)=v$. Set
\[
 \overline R:T_{x'}X\longrightarrow T_xX/L,\qquad
 \overline R(v)=(\diff r)_b(\widetilde v)\bmod L.
\]
Two lifts differ by an element of $\ker(\diff p)_b$, so the map
is well defined. It is surjective since $(\diff r)_b$ is surjective.
Formula \eqref{eq:image} gives
\[
 \rk(\diff s_x)_0=
 \dim L'+\dim L-\dim(L'\cap\ker\overline R).
\]
In particular, the rank gain is between zero and $\dim L$.
If $f=j$ and $\beta$ is the zero section, the image in
\eqref{eq:image} is $L'+L$. This permits successive combinations
of local sprays, using the extension lemma, without assuming
that an arbitrary composition of sprays is a vector bundle over $X$.
\end{remark}

Assertion~(i) of the following corollary allows us to transfer
domination from one point to another. Assertion~(ii) shows how to
complete a relative spray to a dominating one by lifting the missing
tangent directions from the base.

\begin{corollary}
\label{cor:transport}
Let $X$ be smooth and complete, $x\in X$, and $f:U\to U'$ a
morphism between open subsets of $X$ with $x\in U$ and $f(x)=x'$.
Let $r':E'\to X$ be a local spray of rank $k$ with bundle projection
$p':E'\to U'$. Suppose that $r'$ admits a returning section $\beta$
over $f$. Set $b=\beta(x)$.
\begin{enumerate}
\item[$(i)$] If some local spray dominates at $x'$, then there exists a local
spray dominating at $x$.
\item[$(ii)$] Suppose that $q:X\to S$ is a morphism to a smooth variety,
smooth at $x$, and that $r'$ is relative to $q$. Assume that
\[
  (\diff r')_b(T_b E'_{x'})=\ker(\diff q)_x.
\]
Let $F:U\times\A^m\to X$ satisfy $F(y,0)=f(y)$ and suppose that
$t\mapsto q(F(x,t))$ has surjective differential at $0$.
After possibly shrinking $U$ around $x$, there exists a local spray
$s:U\times\A^{m+k}\to X$ dominating at $x$ and satisfying
\[
 q(s(y,t,\lambda))=q(F(y,t)).
\]
\end{enumerate}
\end{corollary}

\begin{proof}
By the extension lemma (see \cite[Proposition~2.1]{KZ25}),
there exists a global spray $r:E\to X$
with bundle projection $p:E\to X$ and a vector bundle isomorphism
\[
  \psi:E'|_{U'_0}\xrightarrow{\sim}E|_{U'_0}
\]
over a smaller open neighborhood $U'_0\subset U'$ of $x'$ such that
$r\circ\psi=r'$ on $E'|_{U'_0}$. Shrink $U$ to an affine neighborhood
of $x$ with $f(U)\subset U'_0$. Then $\psi\circ\beta$ is a returning
section for $r$. Since $\psi$ identifies the fibers over $x'$, we have
\[
  (\diff r)_{\psi(b)}(T_{\psi(b)}E_{x'})
  =(\diff r')_b(T_b E'_{x'}).
\]
In case~(ii), $q\circ r=q\circ p$ over $U'_0$ and hence on $E$ by density.
We retain the notation $\beta$ and $b$ for $\psi\circ\beta$ and
$\psi(b)$, respectively.

For (i), trivialize a dominating local spray $s'$ near $x'$ and
shrink $U$ again if necessary, keeping it affine. Apply
Lemma~\ref{lem:return} to $F(y,t)=s'(f(y),t)$. Here $L'=T_{x'}X$,
so the resulting spray dominates at $x$. This proves~(i).

For (ii), observe first that
\[
 q(x')=q(p(b))=q(r(b))=q(x).
\]
Apply Lemma~\ref{lem:return} to $F$. Since $s=r\circ\Phi$ and
$q\circ r=q\circ p$, we have
\[
 q(s(y,t,\lambda))=q(p(\Phi(y,t,\lambda)))=q(F(y,t)).
\]
Formula \eqref{eq:image} gives
\[
  \im(\diff s_x)_0\supset
  (\diff r)_b(\ker(\diff p)_b)=\ker(\diff q)_x.
\]
Differentiating the preceding identity for $q\circ s$ at
$(x,0,0)$ in the parameter directions gives
\[
 (\diff q)_x\bigl(\im(\diff s_x)_0\bigr)
    =(\diff q)_{x'}(L')=T_{q(x)}S.
\]
Thus $\im(\diff s_x)_0=T_xX$, as required.
\end{proof}

\begin{remark}
Let $X$ be a smooth complete variety. Suppose that
$a:U\times\A^1\to X$ is a local spray and that, for some $\tau\in\A^1$,
the morphism $f(y)=a(y,\tau)$ induces an isomorphism
$U_0\xrightarrow{\sim}U'_0$ between open subsets of $X$.
Then
\[
 r'(z,b)=a(f^{-1}(z),\tau+b)
\]
defines a local spray on $U'_0$ with $r'(z,-\tau)=f^{-1}(z)$.
Fix $x\in U_0$ and set $x'=f(x)$. The constant parameter $-\tau$
gives the returning section $\beta(y)=(f(y),-\tau)$ over $f|_{U_0}$.
For any family $F$ as in Lemma~\ref{lem:return} with $F(y,0)=f(y)$,
set $L'=\im(\diff F_x)_0$ and $L_x=\im(\diff a_x)_0$.
Since $a(y,0)=y$, we have
\[
 (\diff r')_{(x',-\tau)}(v,\xi)
 =(\diff f^{-1})_{x'}(v)+(\diff a_x)_0(\xi)
 \qquad (v\in T_{x'}X,\ \xi\in T_0\A^1),
\]
where we identify $T_{-\tau}\A^1$ with $T_0\A^1$ by translation.
Thus, after extending $r'$ to a global spray $r$ as in the proof
of Corollary~\ref{cor:transport}, formula \eqref{eq:image} reads
\[
 \im(\diff s_x)_0=(\diff f^{-1})_{x'}(L')+L_x.
\]
We use the birational inverse only on the base $U'_0$ of the shifted spray.
\end{remark}

\section{Relative sprays on quadric fibrations}\label{sec:quadrics}

Given a quadric fibration, the following construction provides a relatively
dominating spray and a regular return on the same open set. It applies also at smooth points of
singular quadric fibers.

\begin{lemma}\label{lem:quadric}
Let $S$ be a smooth variety, $\mathcal E$ a vector bundle
of rank $d+2$ over $S$, and
$\widetilde q:\mathcal P=\PP_S(\mathcal E)\to S$ the associated
projective bundle.
Let $Z\subset\mathcal P$ be a relative quadric hypersurface,
and let $q=\widetilde q|_Z:Z\to S$ be the resulting quadric fibration.
Denote by $Z^\circ$ the open subset of $Z$ where $q$ is smooth.
For every $z_0\in Z^\circ$ there exist an open neighborhood
$V\subset Z^\circ$ of $z_0$, a rank-$d$ vector bundle
$\rho:E\to V$, and a relative local spray $r:E\to Z^\circ$ such that
\[
   (\rho,r):E\longrightarrow V\times_S Z
\]
is an open immersion with image $\Omega$ containing the diagonal of $V$.
The open subset $\Omega\cap(V\times_S V)$ is invariant under
interchange of the two factors. Consequently, whenever $z,z'\in V$
and $z'=r(z,a)$ for some $a\in E_z$, there exists a unique returning
parameter $a'\in E_{z'}$ such that $r(z',a')=z$. Moreover, $a'$
depends regularly on $(z,z')$.

For every $a\in E_z$,
the vertical differential
\[
   (\diff r)_a:T_aE_z\longrightarrow\ker(\diff q)_{r(a)}
\]
is an isomorphism.
\end{lemma}

\begin{proof}
After restricting $S$ to an open neighborhood of $q(z_0)$,
we trivialize the ambient vector bundle $\mathcal E$ and the line
bundle in which the quadratic form takes values. Thus, writing
$M=\OO_S^{d+2}$ on this open set, we may suppose that $Z\subset\PP_S(M)$ is given
by a quadratic form
\[
   b_s(v,v)=0,
\]
where $b_s$ is a symmetric bilinear form on $M_s$ depending regularly
on $s\in S$. The form is allowed to be degenerate.

Let $z_0=[v_0]\in Z$ and $s_0=q(z_0)\in S$. The smoothness of $q$ at $z_0$ means that
$v_0$ is not in the radical of $b_{s_0}$.
Choose a local section $u$ of $M$ with
$b_{s_0}(u,v_0)\ne0$.
Let $V$ be the open subset of $Z$ on which
$b_{q(z)}(u,v)\ne0$ for a nonzero (equivalently, for every) representative
$v$ of $z$. For $z\in V$, denote by $v=v(z)$ its unique representative
satisfying $b(u,v)=1$. This representative varies regularly with $z$.
We omit the subscript $q(z)$ from $b=b_{q(z)}$ below.

Set
\[
  e=e(z)=u-\frac{b(u,u)}{2}v.
\]
The identities
\[
  b(v,v)=b(e,e)=0,\qquad b(v,e)=1
\]
show that $H_z=\spanof(v,e)$ is a nondegenerate hyperbolic plane.
Consequently,
\[
  M_{q(z)}=H_z\oplus E_z,\qquad
  E_z=\{a:b(a,v)=b(a,e)=0\}.
\]
In fact, the vector bundle morphism
\[
  (q|_V)^*M\longrightarrow\OO_V^{\oplus 2},
  \qquad a\longmapsto(b(a,e),b(a,v))
\]
is split surjective, with splitting $(c,d')\mapsto cv+d'e$.
Its kernel is the rank-$d$ vector bundle $E$ with fibers $E_z$.
Nondegeneracy of $b$ on $M_{q(z)}$ is not needed.

Define
\begin{equation}\label{eq:quadric}
  r(z,a)=\left[v+a-\frac{b(a,a)}{2}e\right],
  \qquad a\in E_z,
\end{equation}
where \([w]\in\PP(M_{q(z)})\) denotes the projective class of a nonzero vector \(w\in M_{q(z)}\).
Set \(w=v+a-\frac{b(a,a)}{2}e\). Then
\[
b(w,w)=b(a,a)-b(a,a)b(v,e)=0,
\qquad
b(w,e)=b(v,e)=1.
\]
In particular, $w$ is nonzero for every $a$.
Hence \eqref{eq:quadric} defines a morphism on the entire total space
of $E$, with $q(r(z,a))=q(z)$ and $r(z,0)=z$.

For a fixed $z$, consider the affine open subset
\[
 \Omega_z=\{[w]\in Z_{q(z)}:b(w,e(z))\ne0\}.
\]
Normalize the representative $w$ by $b(w,e(z))=1$. The orthogonal
decomposition gives
\[
   w=v+a+\lambda e,\qquad a\in E_z.
\]
Since $b(w,w)=0$, one has $2\lambda+b(a,a)=0$.
Since $\lambda=b(w,v)$, the inverse of the isomorphism
$r_z:E_z\to\Omega_z$ is given explicitly by
\[
  a=w-v-b(w,v)e.
\]
The normalization and this formula are regular in both $z$ and $[w]$.
They provide the inverse to $(\rho,r)$ on the open subset
\begin{equation}\label{eq:omega}
   \Omega=\{(z,[w])\in V\times_S Z:b(w,e(z))\ne0\}.
\end{equation}
The diagonal is contained in $\Omega$ since $b(v,e)=1$.
Every point of $\Omega_z$ is a smooth point of its quadric fiber
(its representative has nonzero pairing with $e$).
Since $T_{r(a)}Z_{q(z)}=\ker(\diff q)_{r(a)}$, the assertion on
the vertical differential follows from the isomorphism $r_z$.

It remains to prove the symmetry of $\Omega\cap(V\times_S V)$.
Let $z=[v]$ and $z'=[v']$ lie in $V$ over the same point of $S$.
Normalize both representatives by $b(u,v)=b(u,v')=1$.
Since $u$ is a section over the base, we use the same vector $u$
for both points. Hence
\[
  b(v',e(z))=1-\frac{b(u,u)}{2}b(v',v)=b(v,e(z')).
\]
By \eqref{eq:omega}, we have $(z,z')\in\Omega$ if and only if
$(z',z)\in\Omega$.
The returning parameter is given by
\[
  a'=(\rho,r)^{-1}(z',z).
\]
Its uniqueness and regular dependence on $(z,z')$ follow from the
fact that $(\rho,r):E\to\Omega$ is an isomorphism.
\end{proof}

\begin{remark}
The point $z$ itself supplies an isotropic line. Thus the construction
requires neither a rational section of $q$ nor isotropy of the quadratic
form over $\Bbbk(S)$.
\end{remark}
\begin{remark}\label{rem:pair}
For $d=1$, let $z,z'$ be smooth points on the same irreducible
component of a conic. We may choose $V$ and $\Omega$ so that
$z,z'\in V$ and $(z,z'),(z',z)\in\Omega$. Indeed, on a smooth
conic choose a point $[u]$ distinct from $z$ and $z'$. On a conic
consisting of two lines choose $[u]$ on the other line, away from
the node. In either case $b(u,u)=0$ and $u$ pairs nontrivially with
both representatives. Extend $u$ to a local section of $\mathcal E$
over the base. On the given fiber $e(z)=e(z')=u$, as required.
The extension need not be isotropic on other fibers. A double
line has no smooth points as a conic scheme.
\end{remark}

\section{Ellipticity of Verra-type varieties}\label{sec:verra}

In this section we prove Theorem~\ref{thm:verra}. Let $\pi:X\to Y=\PP^m\times\PP^n$
be a Verra-type double cover with branch divisor $B$. We write
$p_i=\pr_i\circ\pi$ for the two projections.

\subsection{The two fibrations and their tangent spaces}\label{subsec:verratangent}

Let $h$ be a section of $\OO_Y(2,2)$ defining the branching divisor
$B$. In the total space of the line bundle $L=\OO_Y(1,1)$, the
double cover $\pi:X\to Y$ is defined by the equation $w^2=h(y)$,
where $y\in Y$, $w\in L_y$, and $w^2\in L_y^{\otimes 2}$.
The projections $p_1:X\to\PP^m$ and $p_2:X\to\PP^n$ are flat, as
compositions of the finite flat double cover $\pi$ and the product
projections. They are quadric fibrations of relative dimensions
$n$ and $m$, respectively. Indeed, for $p_1$ we use the projective bundle over the first factor
$\PP_{\PP^m}(\OO_{\PP^m}^{\oplus(n+1)}\oplus\OO_{\PP^m}(1))$.
For a nonzero vector $v$ representing a point of the second factor,
we evaluate $w\in L_{(u,[v])}=\OO_{\PP^m}(1)_u\otimes(\Bbbk v)^*$
at $v$ and set $\xi=w(v)$. Scaling $v$ scales $\xi$ by the same
factor, so $[v:\xi]$ is a well-defined point of the projective bundle.
After trivializing $\OO_{\PP^m}(1)$ on the first factor, we obtain
the equation
\begin{equation}\label{eq:verraquadric}
    \xi^2=Q_u(v_0,\ldots,v_n),
\end{equation}
where $Q_u$ is a quadratic form in the $v_j$ with coefficients
regular on the base. Since $v=0$ in \eqref{eq:verraquadric} would imply $\xi=0$, projection
to $[v]$ is everywhere defined and gives the original double cover.
The same description with the factors interchanged holds for $p_2$. In particular, Lemma~\ref{lem:quadric}
applies at all relative smooth points of both projections.

Set $X^\circ=X\setminus \Ram$, where $\Ram\simeq B$ is the ramification divisor on $X$.
At each $x'\in X^\circ$, the
differential of $\pi$ identifies $T_{x'}X$ with the tangent space
to the product. In particular, both projections are smooth there
and
\begin{equation}\label{eq:split}
  T_{x'}X=\ker(\diff p_1)_{x'}\oplus\ker(\diff p_2)_{x'}.
\end{equation}

At a point $x\in \Ram$, we use affine local coordinates
$(u_1,\ldots,u_m,v_1,\ldots,v_n)$ on $Y$ and a local equation of the cover
\[
   z^2=h(u_1,\ldots,u_m,v_1,\ldots,v_n).
\]
Here $\Ram$ is given by $z=0$, and $\diff h\ne0$ at $\pi(x)$
since $B$ is smooth. At $x$ the tangent equation is
\[
   \sum_i h_{u_i}\,\diff u_i+\sum_j h_{v_j}\,\diff v_j=0,
\]
with $\diff z$ unconstrained. By flatness and the fiberwise
Jacobian criterion, the projection $p_1$ is smooth at $x$
if and only if at least one of the partial derivatives
$\partial h/\partial v_j$ is nonzero at $\pi(x)$, and
analogously for $p_2$ with the $u_i$-derivatives. Thus at least
one of $p_1,p_2$ is smooth at $x$. Also,
\begin{equation}\label{eq:transverse}
  K_x=\ker(\diff\pi)_x\subset\ker(\diff p_i)_x
  \quad(i=1,2)
\end{equation}
is the line in the $z$-direction and is transverse to $T_x\Ram$.
When both projections are smooth at $x$, we have
\[
   \ker(\diff p_1)_x\cap\ker(\diff p_2)_x=K_x,\qquad
   \dim\bigl(\ker(\diff p_1)_x+\ker(\diff p_2)_x\bigr)=m+n-1.
\]
The sum of the two vertical tangent spaces thus has codimension one
in $T_xX$. Their common line $K_x$ allows us to move off $\Ram$, where
\eqref{eq:split} holds.

\subsection{A return from the unramified locus}

We fix an arbitrary point $x\in X$. As shown in
Subsection~\ref{subsec:verratangent}, at least one of the projections
$p_1,p_2$ is smooth at $x$. Interchanging the factors
(and hence $m$ and $n$) if necessary, we may assume that $p_1$ is smooth at $x$.
We apply Lemma~\ref{lem:quadric} to $p_1$, obtaining a relative local
spray $r:E\to X$ on a rank-$n$ vector bundle $\rho:E\to V$ over a
neighborhood $V$ of $x$. We denote by $\Omega\subset V\times_{\PP^m}X$
the open image of $(\rho,r)$, as in \eqref{eq:omega}.

Our first objective is to construct a morphism
\[
  f:U\longrightarrow V\cap X^\circ
\]
defined on an open neighborhood $U$ of $x$, such that
\[
  p_1\circ f=p_1|_U,
  \qquad (f(y),y)\in\Omega\quad\text{for all }y\in U.
\]
The inverse of $(\rho,r)$ on $\Omega$ will then provide a returning
section $\beta$ of $f^*E$ satisfying $r(\beta(y))=y$, as required
in Lemma~\ref{lem:return}.

If $x\in X^\circ$, we take $f$ to be the inclusion of an open
neighborhood $U\subset V\cap X^\circ$ of $x$ and set $x'=x$.
The defining conditions on $f$ are then satisfied because $\Omega$
contains the diagonal.

We now assume that $x\in \Ram$. By Lemma~\ref{lem:quadric} and
\eqref{eq:transverse}, we can choose $a\in E_x$ such that the
curve $c(t)=r(x,ta)$ has a nonzero tangent vector in $K_x$ at $t=0$.
Thus $c$ is transverse to $\Ram$ at $x$. Since $c(0)=x\in V$, for a
general $t_0\in\A^1$ we have $x'=c(t_0)\in V\setminus \Ram$.

We extend $t_0a$ to a regular section $\alpha$ of $E$ over an open
neighborhood $U\subset V$ of $x$ and set $f(y)=r(y,\alpha(y))$.
Since $f(x)=x'$, after shrinking $U$ we have $f(U)\subset V\setminus \Ram$.
By construction, $p_1\circ f=p_1|_U$ and $(y,f(y))\in\Omega$.
Both points belong to $V$, so the symmetry in Lemma~\ref{lem:quadric}
gives $(f(y),y)\in\Omega$ for all $y\in U$.

In both cases we obtain a regular section of $f^*E$ by setting
\[
   \beta(y)=(\rho,r)^{-1}(f(y),y).
\]
By Lemma~\ref{lem:quadric}, this section satisfies
\begin{equation}\label{eq:returndata}
  r(\beta(y))=y,\qquad
  (\diff r)_{\beta(x)}(T_{\beta(x)}E_{x'})
        =\ker(\diff p_1)_x.
\end{equation}
In the unramified case, $\beta(y)=0_y$. In both cases $x'\in X^\circ$.

\subsection{Domination at the original point}

Since $x'\in X^\circ$, we can apply Lemma~\ref{lem:quadric}
to $p_2$ at $x'$. On a neighborhood $V'$ of $x'$, we trivialize
the resulting vector bundle to obtain a relative local spray
\[
  s_2:V'\times\A^m\longrightarrow X,\qquad
  (\diff s_2)_{(x',0)}(T_0\A^m)=\ker(\diff p_2)_{x'}.
\]
We shrink $U$ to an affine neighborhood of $x$ with
$f(U)\subset V'$, and set
\[
  F:U\times\A^m\longrightarrow X,\qquad
  F(y,t)=s_2(f(y),t).
\]
By \eqref{eq:split}, the linear map
\[
  (\diff p_1)_{x'}:\ker(\diff p_2)_{x'}
       \longrightarrow T_{p_1(x')}\PP^m
\]
is an isomorphism. Hence the differential of $t\mapsto p_1(F(x,t))$
at $t=0$ maps $T_0\A^m$ onto $T_{p_1(x)}\PP^m$, since $p_1(x')=p_1(x)$.
Also, $F(y,0)=f(y)$.

By \eqref{eq:returndata}, Corollary~\ref{cor:transport}(ii) applies
to $q=p_1$, the spray $r$ of rank $n$, the returning section $\beta$
and the morphism $F$. It gives a local spray of rank $m+n$ dominating
at $x$. Since $m+n=\dim X$, its vertical differential at the zero
vector over $x$ is an isomorphism.

Since $x$ was arbitrary, the Gromov localization principle recalled in
Section~\ref{sec:intro} proves Theorem~\ref{thm:verra}.
\hfill$\square$

\section{Rationality and rational sections}\label{sec:rationality}

The following elementary observation specifies a range in which
Theorem~\ref{thm:verra} is also a consequence of Banecki's theorem.

\begin{proposition}\label{prop:rational}
If $n\geq\binom{m+1}{2}$, then the projection $p_1:X\to\PP^m$
has a regular section and $X$ is rational. The analogous assertion holds
for $p_2$ if $m\geq\binom{n+1}{2}$.
\end{proposition}

\begin{proof}
Write the equation of the cover as $w^2=h(u,v)$, using
bihomogeneous coordinates $u=(u_0,\ldots,u_m)$ and
$v=(v_0,\ldots,v_n)$. We look for a constant point $[v_*]\in\PP^n$
and a linear form $\ell(u)=\sum_{i=0}^m b_i u_i$ such that
\begin{equation}\label{eq:constantsection}
   h(u,v_*)=\ell(u)^2.
\end{equation}
Equating coefficients of the monomials of degree two in $u$ yields
$\binom{m+2}{2}$ homogeneous quadratic equations in the projective
space $\PP^{m+n+1}$ with coordinates $(v_*,b_0,\ldots,b_m)$.
The dimension inequality
\[
  m+n+1\geq\binom{m+2}{2}
  \quad\Longleftrightarrow\quad n\geq\binom{m+1}{2}
\]
ensures that these equations have a common solution.
At such a solution $v_*$ cannot be zero, since otherwise
$\ell^2=0$ would imply $b_i=0$ for every $i$.
Equation~\eqref{eq:constantsection} therefore lifts the embedding
$u\mapsto(u,[v_*])$ to a section of $p_1$ (using the trivialization
of $\OO_{\PP^n}(1)$ at $[v_*]$ determined by the representative $v_*$).

The generic fiber of $p_1$ is a smooth quadric over $\Bbbk(\PP^m)$
by generic smoothness. Since it has a point over that field,
it is rational over the field by projection from the point.
As $\PP^m$ is rational, so is $X$. Interchanging the factors gives
the assertion for $p_2$.
\end{proof}

In fact, the bound in Proposition~\ref{prop:rational} is sharp
for the existence of rational sections in the very general case.

\begin{proposition}\label{prop:nosection}
If $n<\binom{m+1}{2}$, then for a very general smooth double cover
as in Theorem~\ref{thm:verra}, the fibration $p_1:X\to\PP^m$
has no rational section.
\end{proposition}

\begin{proof}
Set $t_i=u_i/u_0$ for $1\leq i\leq m$.
There are $m+\binom m2=\binom{m+1}{2}$ distinct nonconstant
square-free monomials of degree at most two in the $t_i$.
Choose $n+1$ of them, say $M_0,\ldots,M_n$.
Consider the specialization
\[
  h_0(u,v)=\sum_{j=0}^n u_0^2 M_j(u_1/u_0,\ldots,u_m/u_0)v_j^2.
\]
The generic quadric of the corresponding double cover has equation
\[
  w^2-\sum_{j=0}^n M_j(t)v_j^2=0
\]
over $K=\Bbbk(t_1,\ldots,t_m)$. Let $\nu:K^*\to\mathbb Z^m$
be the monomial valuation for the lexicographic order, with
$\nu(t_i)$ the $i$-th standard basis vector. Explicitly, for a
nonzero polynomial $P$, $\nu(P)$ is the least exponent vector of
its monomials in lexicographic order, and
$\nu(P/Q)=\nu(P)-\nu(Q)$.
The values of the coefficients $1,-M_0,\ldots,-M_n$ are pairwise
distinct modulo $2\mathbb Z^m$. Multiplication by a nonzero square
preserves the residue class of the value. Thus for any nonzero tuple
$(w,v_0,\ldots,v_n)$ over $K$, the nonzero terms of the quadratic
form have pairwise distinct values. The term of least value is
therefore unique, so the sum cannot vanish. The form is anisotropic.

To pass to the very general member, let $H$ be the affine space
of forms of bidegree $(2,2)$. Given a rational section, clear
denominators on $u_0=1$ and homogenize to obtain homogeneous
polynomials $v_j(u)$ of a common degree $k\geq 0$ and $w(u)$ of
degree $k+1$, not all zero, satisfying identically
\[
   w(u)^2=h(u,v(u)).
\]
Conversely, the $v_j$ cannot all vanish identically, since then
$w$ would vanish identically as well. The tuple thus defines a
section on the nonempty open set where the $v_j$ do not vanish
simultaneously. For each fixed $k$, the equations on the
coefficients define a closed incidence subset of $H$ times
the projective space of tuples $(v_0,\ldots,v_n,w)$.
The projection to $H$ is proper, so its image is closed.
The image omits $h_0$ by anisotropy of the specialized quadratic form.
Here we do not need the branch divisor of $h_0$ to be smooth.
Each such image is a cone in $H$. Indeed, replacing $h$ by $ch$
for $c\in\Bbbk^*$ amounts to replacing $w$ by $\sqrt{c}\,w$, and
the zero form belongs to the image. We thus obtain a proper closed
subset of $\PP(H)$ for each $k$. Their countable union contains
every smooth branch divisor for which $p_1$ has a rational section.
This proves the assertion.
\end{proof}

For example, let $(m,n)=(2,3)$. By Proposition~\ref{prop:rational},
$p_1$ has a regular section and $X$ is rational for every smooth
member of this family. Yet for a very general member, $p_2$ has
no rational section by Proposition~\ref{prop:nosection} with the
factors interchanged.

Assuming $m\leq n$, we summarize the preceding discussion in the
following table.
\begin{center}
\renewcommand{\arraystretch}{1.4}
\begin{tabular}{@{}l@{\hspace{2em}}p{0.61\linewidth}@{}}
\hline
\textbf{Dimensions} & \textbf{Conclusion for $X$}\\
\hline
$m=1$ & Rational.\\
$m=n=2$ & Irrational for a very general complex member \cite{Guere}.\\
$m=2,\ n\geq 3$ & Rational.\\
$m\geq 3,\ n\geq\binom{m+1}{2}$ & Rational.\\
$3\leq m\leq n<\binom{m+1}{2}$ &
For a very general member, neither projection admits a rational section.\\[3pt]
\hline
\end{tabular}
\end{center}
In the three cases where rationality is asserted, it holds for every
smooth member. In the last case, the absence of rational sections of
both projections leaves open the possibility that $X$ is rational by
some other construction.

\section{Conics on an ordinary Gushel--Mukai fourfold}\label{sec:GM}

We now turn to the proof of Theorem~\ref{thm:gm}. Let
\[
 X=\Gr(2,V_5)\cap H\cap Q\subset\PP(\textstyle\bigwedge^2V_5)
\]
be a smooth ordinary Gushel--Mukai fourfold, as in Section~\ref{sec:intro}.
In this section we introduce a family of conics on $X$ and show how
to transport local sprays along these conics by means of
Corollary~\ref{cor:transport}(i).

\subsection{The incidence variety and the conic fibration}\label{subsec:incidence}

Let $H$ be defined by a skew-symmetric form $\omega$ of rank four on
$V_5$, and set $R=\ker\omega$, a one-dimensional subspace of $V_5$.
The smooth hyperplane section $M=\Gr(2,V_5)\cap H$ parametrizes
two-dimensional $\omega$-isotropic subspaces $U\subset V_5$.
Since all skew-symmetric forms of rank four on $V_5$ are equivalent
under $\mathrm{GL}(V_5)$, we may fix $H$ once and for all.
Thus, to obtain a general ordinary Gushel--Mukai fourfold $X=M\cap Q$,
it suffices to vary the quadric $Q\subset\PP^9$.

Let $\mathcal U$ be the restriction to $X$ of the tautological rank-two
subbundle on $\Gr(2,V_5)$.
We use the incidence diagram
\[
\begin{tikzcd}[row sep=2em,column sep=4em]
Y=\PP_X(\mathcal U) \arrow[r,"q"] \arrow[d,"p"']
 & \PP(V_5)\\
X &
\end{tikzcd}
\qquad
 p(U,\ell)=U,\qquad q(U,\ell)=\ell .
\]
We write $[U]$ for the point of $X$ represented by $U$.
For a one-dimensional subspace $\ell\subset V_5$ distinct from $R=\ker\omega$,
the two-dimensional isotropic subspaces containing $\ell$ form a
projective plane, linearly embedded in the ambient Pl\"ucker space,
\[
 \Pi_\ell=\PP(\ell^{\perp_\omega}/\ell)
 \simeq\PP(\ell\wedge\ell^{\perp_\omega})
 \subset M\subset\PP(\textstyle\bigwedge^2 V_5)\simeq\PP^9.
\]
These planes form a projective plane bundle over
$S=\PP(V_5)\setminus\{[R]\}$. The fiber of $q$ over $[\ell]$ is naturally
identified by $p$ with the plane conic
\[
 C_\ell=\Pi_\ell\cap Q\subset X.
\]
The morphism $q\colon Y\to\PP(V_5)$ is the first quadric fibration
of Debarre and Kuznetsov~\cite[Proposition~4.5]{DK18}, which in our case
is a conic fibration over $S$.

For general $Q$ no plane $\Pi_\ell$ is contained in $Q$. Indeed,
the planes in question vary in a four-dimensional family, and
containing a fixed plane imposes six independent linear conditions
on a quadric. Thus every fiber of $q$ over $S$ is a plane conic,
possibly singular. Since all these conics have the same Hilbert
polynomial $2t+1$, the restriction
\[
 q|_{q^{-1}(S)}\colon q^{-1}(S)\longrightarrow S
\]
is a flat conic bundle.
By generic smoothness its general fiber is a smooth conic.

Over $[R]$ the fiber is different. The two-dimensional isotropic subspaces containing $R$
form a linear $\PP(V_5/R)\simeq\PP^3$ in $M$. Since $Q\subset\PP^9$ is general,
its intersection with this $\PP^3$ is a smooth quadric surface.
Thus $p$ identifies the unique two-dimensional fiber $q^{-1}([R])$
of $q\colon Y\to\PP^4$ with
\[
 \Sigma=\{[U]\in X:R\subset U\}.
\]

The conics $C_\ell$, $[\ell]\in S$, form a covering family on $X$.
Through a point $x=[U]\in X$ pass precisely the members of this family
parametrized by
\[
 \PP(U)\cap S=
 \begin{cases}
 \PP(U)\simeq\PP^1, & x\notin\Sigma,\\
 \PP(U)\setminus\{[R]\}\simeq\A^1, & x\in\Sigma.
 \end{cases}
\]
Any two distinct members of this family have at most one point in common.
Indeed, if $[U]\in C_\ell\cap C_{\ell'}$ with $\ell\ne\ell'$, then
$U=\ell\oplus\ell'$.

\subsection{Returning sprays along conics}

\begin{definition}\label{def:direct}
Two points $x,x'\in X$ are said to be \emph{directly connected} if,
for some $\ell\ne R$, they are smooth points of $C_\ell$ lying on
the same irreducible component of $C_\ell$.
\end{definition}

\begin{lemma}\label{lem:admissible}
Suppose $x,x'$ are directly connected. There exist an open
neighborhood $\mathcal V$ of $x$ and a morphism $f:\mathcal V\to X$ with $f(x)=x'$
such that $y$ and $f(y)$ are directly connected for all $y\in \mathcal V$.
Moreover, there exists a local spray near $x'$ with a returning
section over $f$ as in Corollary~\ref{cor:transport}(i).
\end{lemma}

\begin{proof}
Write $x=[U]$ and $x'=[U']$, and let $C_\ell$ be a conic directly connecting $x$ and $x'$.
Choose a hyperplane $V_4\subset V_5$ containing $\ell$ but containing
neither $U$ nor $U'$. Set $S_4=\PP(V_4)\cap S$, $Y_4=q^{-1}(S_4)$,
and write $q_4=q|_{Y_4}$ and $p_4=p|_{Y_4}$. On the open subset
\[
 \mathcal V_4=\{[P]\in X:P\not\subset V_4,\ P\cap V_4\ne R\},
\]
the restriction of $p_4$ to $p_4^{-1}(\mathcal V_4)$ has the regular inverse
$\iota([P])=(P,P\cap V_4)$. Indeed, $P\cap V_4$ is the kernel of the
surjective linear map $P\to V_5/V_4$ and hence varies regularly
with $[P]$. In particular, both $x$ and $x'$ lie
in $\mathcal V_4$. The composite $p_4\circ\iota$ is the inclusion $\mathcal V_4\hookrightarrow X$.
\[
\begin{tikzcd}[row sep=2.6em,column sep=4em]
 \mathcal V_4 \arrow[r,hook,"\iota"] \arrow[d,hook]
 &Y_4 \arrow[r,hook] \arrow[d,"q_4"'] \arrow[dl,"p_4"']
 &Y \arrow[d,"q"]\\
 X & S_4 \arrow[r,hook] & \PP(V_5)
\end{tikzcd}
\]

We apply Lemma~\ref{lem:quadric} to $q_4$. By Remark~\ref{rem:pair},
we can choose an open neighborhood $\mathcal W\subset Y_4$ of both
$\iota(x)$ and $\iota(x')$ and a relative local spray $r:E_0\to Y_4$
on a line bundle $\rho_0:E_0\to\mathcal W$ such that
\[
 (\iota(x),\iota(x'))\in
 \Omega=(\rho_0,r)(E_0)\subset\mathcal W\times_{S_4}Y_4.
\]
Then $\mathcal V'=\iota^{-1}(\mathcal W)$ is an open neighborhood
of $x$ and $x'$ in $X$.
Extend the vector taking $\iota(x)$ to $\iota(x')$ to a local
section $\alpha$ of $\iota^*E_0$ near $x$. Set
\[
 f(y)=p\bigl(r(\alpha(y))\bigr).
\]
Here we view $\alpha(y)$ as an element of $(E_0)_{\iota(y)}$.
Since $f(x)=x'$, we can shrink its domain to a neighborhood
$\mathcal V\subset \mathcal V'$ of $x$ with $f(\mathcal V)\subset \mathcal V'$. Then
$\iota(f(y))=r(\alpha(y))$ by uniqueness of the lift over $\mathcal V_4$.
Hence $(\iota(y),\iota(f(y)))\in\Omega$. Both lifts belong to the
irreducible subset $r((E_0)_{\iota(y)})$ of the smooth locus of the
corresponding fiber of $q_4$. Hence their images under $p$ are smooth
points of the conic lying on the same irreducible component, and so
$y$ and $f(y)$ are directly connected.

By symmetry, $(\iota(f(y)),\iota(y))\in\Omega$ as well. On $\mathcal V'$ the
pullback bundle $\iota^*E_0$ carries the local spray
\[
   (z,a)\longmapsto p(r(a)),\qquad a\in(E_0)_{\iota(z)}.
\]
Its returning section over $f$ is given by
\[
 \beta(y)=(\rho_0,r)^{-1}\bigl(\iota(f(y)),\iota(y)\bigr)
       \in (E_0)_{\iota(f(y))}.
\]
It is regular and satisfies $p(r(\beta(y)))=y$.
\end{proof}

\section{Tangent directions and generic domination}\label{sec:tangent}

Fix $x=[U]\in X$, set $F_U=V_5/U$, and choose a basis $(u_1,u_2)$ of $U$.
The tangent space of the Grassmannian at $x$ is
$\Hom(U,F_U)\simeq F_U\oplus F_U$.
Differentiating the equations of $H$ and $Q$ at $x$, we obtain two
linear equations on $T_x\Gr(2,V_5)$ defining the subspace
\[
 T_xX=T_x\Gr(2,V_5)\cap T_xH\cap T_xQ.
\]
We can write these equations in the form
\[
 A_1(a)+A_2(b)=0,\qquad B_1(a)+B_2(b)=0.
\]
Here $a,b\in F_U$ and $A_1,A_2,B_1,B_2\in F_U^*$. Let
$z=u_1\wedge u_2$ and let $\tilde a,\tilde b\in V_5$ be lifts of $a,b$.
Then
\[
 \begin{aligned}
 A_1(a)&=\omega(\tilde a,u_2), &
 A_2(b)&=\omega(u_1,\tilde b),\\
 B_1(a)&=(\diff Q)_z(\tilde a\wedge u_2), &
 B_2(b)&=(\diff Q)_z(u_1\wedge\tilde b).
 \end{aligned}
\]
These expressions are independent of the lifts since $U$ is isotropic
and $(\diff Q)_z(z)=2Q(z)=0$.

For a line $\ell\subset U$, let $[s:t]\in\PP(U^*)$ represent
a covector $\lambda$ with $\ker\lambda=\ell$. The
homomorphisms vanishing on $\ell$ have the form $(sv,tv)$ with
$v\in F_U$. Such a homomorphism belongs to $T_xX$ precisely when
\begin{equation}\label{eq:matrix}
 M_x(s,t)v=0,\qquad
 M_x(s,t)=
 \begin{pmatrix}sA_1+tA_2\\ sB_1+tB_2\end{pmatrix}.
\end{equation}
For $\ell\ne R$, the point $x$ is smooth on $C_\ell$ exactly
when this matrix has rank two. In this case
$T_xC_\ell$ is the line of tensors $\lambda\otimes v$ for
$v\in\ker M_x(s,t)$.

\begin{lemma}\label{lem:directions}
Let $X$ be general. For every $x=[U]\in X$, the conic $C_\ell$
is smooth for all but finitely many lines $\ell\subset U$, $\ell\ne R$.
\end{lemma}

\begin{proof}
Fix $x=[U]\in M$ and vary the ambient quadric $Q$ subject to $Q(x)=0$.
Choose a complement of $U$ in $V_5$ and identify it with $F_U$.
The decomposition $V_5=U\oplus F_U$ induces the decomposition
\[
 \bigwedge^2 V_5=\Bbbk z\oplus T\oplus\bigwedge^2 F_U,
 \qquad z=u_1\wedge u_2,\quad T=U\wedge F_U.
\]
The linear map
\[
 D:F_U\oplus F_U\longrightarrow T,\qquad
 (a,b)\longmapsto a\wedge u_2+u_1\wedge b,
\]
is an isomorphism. The linear form
$(\diff Q)_z$ on $T$ gives the pair $(B_1,B_2)$ via $D$.
This pair and the quadratic form $Q_T=Q|_T$ can be prescribed
independently, since they are the mixed and the purely quadratic
terms on $\Bbbk z\oplus T$.

We first exclude the case where the matrix $M_x(s,t)$ in \eqref{eq:matrix} has rank at most one
for every $[s:t]$. If $R\not\subset U$, then $A_1,A_2$ are independent.
Evaluation at $[1:0]$, $[0:1]$ and $[1:1]$ gives
$(B_1,B_2)=c(A_1,A_2)$, imposing five conditions on the pair.
If $R\subset U$, choose $u_1$ spanning $R$. Then $A_1\ne0$, $A_2=0$,
and the rank condition forces $B_1,B_2\in\Bbbk A_1$, imposing four
conditions.

Suppose now that $M_x(s,t)$ has rank two for general $[s:t]$.
Let $v=v(s,t)$ be the vector of its signed maximal minors.
For general $[s:t]\in\PP(U^*)$, the corresponding conic $C_\ell$
is smooth at $x$, and its projective tangent line at $x$ is
\[
 L_{s,t}=\PP\langle z,D(sv,tv)\rangle\subset\Pi_\ell.
\]
Indeed, $D(sv,tv)=v\wedge(su_2-tu_1)$, where $su_2-tu_1$ spans
$\ell=\ker\lambda$.
If $C_\ell$ is singular, it is then the union of two distinct
lines, one of which is $L_{s,t}$. Hence, if the general conic
through $x$ in this family is singular, we have the polynomial identity
\begin{equation}\label{eq:tangentline}
 Q_T\bigl(D(sv,tv)\bigr)\equiv0.
\end{equation}

Fix $(B_1,B_2)$, so that $v$ is fixed. If $[v(s,t)]$ is nonconstant,
two coordinates $f,g$ of $v$ are linearly independent. The four forms
$sf,tf,sg,tg$ span a space of dimension at least three, since
$f\langle s,t\rangle$ and $g\langle s,t\rangle$ are distinct.
Choose three independent forms in their span and take linear
combinations with distinct orders of vanishing $\nu_1<\nu_2<\nu_3$ at a fixed
point of $\PP^1$. Among their pairwise products, including squares,
five have distinct orders
\[
 2\nu_1<\nu_1+\nu_2<2\nu_2<\nu_2+\nu_3<2\nu_3.
\]
These products occur as restrictions of quadrics on $T$ under
$(s,t)\mapsto D(sv,tv)$. Thus \eqref{eq:tangentline} imposes at
least five independent linear conditions on $Q_T$.

If $[v(s,t)]$ is constant, cancel the common polynomial factor
of the coordinates of $v$ and denote the resulting vector by
$v_0\ne0$. Now \eqref{eq:tangentline} says that $Q_T$ vanishes on
the two-space spanned by $D(v_0,0)$ and $D(0,v_0)$, imposing three
conditions. When $R\not\subset U$, the line $\Bbbk v_0$ is determined
by $A_1,A_2$ as their common kernel. Thus $B_1(v_0)=B_2(v_0)=0$
imposes two further independent conditions on $(B_1,B_2)$.

The condition that the general conic through $x$ be singular is
algebraic, since it is the identical vanishing of the determinant
of the conic on a trivializing chart of the plane bundle.
Including $Q(x)=0$, the quadrics in question for fixed $x$ have
codimension at least six if $R\not\subset U$ and at least four if
$R\subset U$. The corresponding loci of $x$ in $M$ have dimensions
five and three. The incidence of such pairs $(x,Q)$ consequently
has dimension strictly smaller than the space of quadrics.
A general $Q$ avoids the closure of its image. For each $x\in X$,
smoothness then holds on a nonempty open subset of $\PP(U)$,
as asserted.
\end{proof}

\begin{lemma}\label{lem:cubic}
At a general point $x=[U]$ of a general $X$, every conic $C_\ell$
with $\ell\subset U$ is smooth at $x$. The tangent directions
$[T_xC_\ell]$ form a twisted cubic in $\PP(T_xX)\simeq\PP^3$.
\end{lemma}

\begin{proof}
Consider the six-dimensional incidence variety
\[
  \mathcal I=\{([U],\ell):[U]\in M,\ \ell\subset U,\ \ell\ne R\}.
\]
It is open in a projective line bundle over $M$. For a fixed pair
$([U],\ell)$, the conditions
\[
  Q([U])=0,\qquad \diff(Q|_{\Pi_\ell})_{[U]}=0
\]
impose three independent linear conditions on $Q$. Indeed, ambient
quadrics restrict surjectively to quadrics on the plane $\Pi_\ell$,
and the conditions prescribe the value and two first derivatives
at $[U]$. Thus the incidence variety of triples $([U],\ell,Q)$
satisfying these conditions has dimension $6+N-3=N+3$, where $N$
is the dimension of the projective space of quadrics.

For a general $Q$ the corresponding locus of pairs has dimension
at most three by the fiber dimension theorem. The closure of its
projection to the fourfold $X$ also has dimension at most three.
Choose $x=[U]$ outside this closure with $R\not\subset U$.
Then every $C_\ell$ with $\ell\subset U$ is smooth at $x$, so
\begin{equation}\label{eq:fullrank}
 \rk M_x(s,t)=2\qquad\text{for all }[s:t]\in\PP^1.
\end{equation}
By \eqref{eq:fullrank}, the three signed maximal minors have no common
zero. They give the first map in the exact sequence on $\PP^1$
\[
 0\longrightarrow\OO(-2)\longrightarrow\OO^{\oplus3}
 \xrightarrow{M_x}\OO(1)^{\oplus2}\longrightarrow0.
\]
Dualize and take global sections. Since
$H^0(\OO(-1))=H^1(\OO(-1))=0$, the minors form a basis of
$H^0(\PP^1,\OO(2))$. Let $v(\lambda)$ be the vector of signed minors.
The tensors $\lambda\otimes v(\lambda)$ consequently span a
four-dimensional space. Indeed, their coordinates span the binary
cubics by surjectivity of the multiplication map
$H^0(\OO(1))\otimes H^0(\OO(2))\to H^0(\OO(3))$.
They define a twisted cubic in $\PP(T_xX)\simeq\PP^3$.
\end{proof}

\begin{proposition}\label{prop:generic}
For a general $X$, there exists a nonempty Zariski open subset
$X^\circ\subset X$ such that every point of $X^\circ$ admits a local
dominating spray.
\end{proposition}

\begin{proof}
Recall from Subsection~\ref{subsec:incidence} that the conics $C_\ell$
passing through a general point $x=[U]\in X$ are parametrized by
$\PP(U)\simeq\PP^1$. By Lemma~\ref{lem:cubic}, their tangent directions
at $x$ form a twisted cubic in $\PP(T_xX)\simeq\PP^3$.
Since any four distinct points of a twisted cubic are projectively
independent, we can choose four conics through $x$ with linearly
independent tangent directions at $x$.
For each of them choose a local section of
$p:Y\to X$ through the corresponding lift of $x$.
Such sections exist since $p$ is a Zariski locally trivial $\PP^1$-bundle.
Pull back the rank-one spray of Lemma~\ref{lem:quadric}
over this section and compose its values with $p$. This gives
a local spray on $X$ whose vertical differential at the zero vector over $x$ has image
$T_xC_\ell$. We combine these four sprays successively, using the
extension lemma and Lemma~\ref{lem:return} with $f=j$ and $\beta$
equal to the zero section. By Remark~\ref{rem:rank}, at each step
the image of the vertical differential at $x$ of the resulting spray
is the sum of the corresponding images for the two sprays being combined.
Thus, after three steps, we obtain a local spray dominating at $x$.
\end{proof}

\section{Chains of two smooth conics}\label{sec:connected}

\begin{proposition}\label{prop:connected}
Let $X$ be a general ordinary GM fourfold. For every $x\in X$
there is a dense open subset $X_x\subset X$ such that $x$ can be
joined to every $x'\in X_x$ by a chain of two smooth conics
$C_\ell,C_{\ell'}$ with $\ell,\ell'\ne R$. In particular, there exists a point
$w\in X$ such that $x$ and $w$, as well as $w$ and $x'$, are directly
connected in the sense of Definition~\ref{def:direct}. One conic of this
family does not suffice for a general $x'$.
\end{proposition}

\begin{proof}
Fix $x=[U]$ and let $x'=[U']$ be general in $X$. We may assume
$R\not\subset U'$ and $U\cap U'=0$. Indeed, the locus of $[U']$
with $U'\cap U\ne0$ is swept out by the conics $C_\ell$ for
$\ell\subset U$, $\ell\ne R$, together with $\Sigma$ if $R\subset U$.
It has dimension at most two. This also proves the last assertion.

\smallskip
\noindent\emph{The intermediate point.}
For $\ell=\Bbbk u\subset U$ and $\ell'=\Bbbk u'\subset U'$ the only
two-space containing both lines is $W=\ell\oplus\ell'$. Thus
$[W]\in X$ precisely when
\begin{equation}\label{eq:bridge}
 \omega(u,u')=0,\qquad Q(u\wedge u')=0.
\end{equation}
On $\PP(U)\times\PP(U')\simeq\PP^1\times\PP^1$ these equations
have bidegrees $(1,1)$ and $(2,2)$. Their intersection number is
four, so they have a common zero. This is also clear if an equation
vanishes identically or the two divisors share a component.
If $R\not\subset U$, every solution gives a chain
\[
 x\in C_\ell,\qquad [W]\in C_\ell\cap C_{\ell'},\qquad
 x'\in C_{\ell'}.
\]

\noindent\emph{The case $R\subset U$.}
Write $U=\langle r,h\rangle$ with $R=\Bbbk r$ and $u=ar+bh$.
The first equation in \eqref{eq:bridge} becomes $b\,\omega(h,u')=0$.
The factor $b$ corresponds to the excluded line $\ell=R$.
The remaining equations
\[
 \omega(h,u')=0,\qquad Q(u\wedge u')=0
\]
have bidegrees $(0,1)$ and $(2,2)$, hence intersection number two.
For general $x'$ none of their solutions has $b=0$. Indeed, such
a solution would give $[W]=[R\oplus\ell']$ on the plane section
\[
 \Sigma\cap\PP(h^{\perp_\omega}/R)\ \subset\ \PP(V_5/R).
\]
This section has dimension one since $\Sigma$ is a smooth quadric
surface. For each such $W$, the line $\ell'\subset W$ varies in at
most one dimension, and then $x'\in C_{\ell'}$ varies in one
dimension. The possible endpoints therefore form a set of dimension
at most three.

\smallskip
\noindent\emph{Smoothness of both conics.}
In either case we have found a chain with $\ell,\ell'\ne R$.
If $C_\ell$ is singular, there are only finitely many choices of
$\ell$ by Lemma~\ref{lem:directions}. The successive choices of
$[W]\in C_\ell$, $\ell'\subset W$ and $x'\in C_{\ell'}$ contribute
at most one dimension each. If $C_{\ell'}$ is singular, the pair
$(\ell,[W])$ varies in at most two dimensions. Applying the same
lemma at $[W]$ gives only finitely many choices of $\ell'$, and
$x'$ varies on $C_{\ell'}$. Thus in both cases the closure of the
locus of endpoints has dimension at most three. Removing all the
exceptional loci above gives the required open subset $X_x$.
\end{proof}

\begin{corollary}\label{cor:fourconics}
Any two points of $X$ can be joined by at most four smooth conics
of the family $\{C_\ell\}_{\ell\ne R}$.
\end{corollary}

\begin{proof}
For $x,y\in X$, choose a point in the intersection of the dense
open subsets $X_x$ and $X_y$ and concatenate the two chains.
\end{proof}

A smooth GM fourfold is a Mukai fourfold of Picard number one and index
two. Over $\mathbb C$, Watanabe~\cite[Theorem~5.4]{Wat11} joins two
general points by four lines. Proposition~\ref{prop:connected} joins an
arbitrary point to a general one by two smooth conics. Both chains have
total Pl\"ucker degree four. For two arbitrary points,
Corollary~\ref{cor:fourconics} gives a chain of at most four smooth conics.

\begin{remark}
For fixed $x$ and general $x'$ there are exactly four chains of two smooth conics of this family
if $x\notin\Sigma$ and exactly two if $x\in\Sigma$. Indeed, the
space of chains with both conics smooth is obtained by choosing
successively
\[
 \ell\subset U,\qquad [W]\in C_\ell,\qquad
 \ell'\subset W,\qquad x'\in C_{\ell'}.
\]
At the first and third steps we take the open sets of lines
indexing smooth conics. Each step is smooth of relative dimension
one, so the resulting space is smooth of dimension four. Its
projection to $X$ by the endpoint is dominant by
Proposition~\ref{prop:connected}. By generic smoothness the general
fiber is reduced and zero-dimensional. For such an endpoint the
formula $W=\ell\oplus\ell'$ identifies this fiber scheme-theoretically
with the intersection in \eqref{eq:bridge}, after removing the
factor $b$ when $x\in\Sigma$. Indeed, the direct sum depends
regularly on the two lines, and the proof excludes every unwanted
solution. The two intersection numbers thus count distinct chains.
\end{remark}

\begin{proof}[Proof of Theorem~\ref{thm:gm}]
Let $X^\circ\subset X$ be as in Proposition~\ref{prop:generic}.
By Proposition~\ref{prop:connected}, for each $x\in X$ we may choose
$x'\in X_x\cap X^\circ$ and join $x$ to $x'$ by two smooth conics.
Each conic directly connects the corresponding pair of points.
Applying Lemma~\ref{lem:admissible} and Corollary~\ref{cor:transport}(i)
successively along the chain, starting at its endpoint in $X^\circ$,
we obtain a local spray dominating at $x$. Thus $X$ is locally
elliptic, and by Gromov's localization principle it is algebraically
elliptic.
\end{proof}

\medskip
\noindent\textbf{AI disclosure.} This paper grew out of
mathematical discussions between Mikhail Zaidenberg and ChatGPT Sol~6.2. 
ChatGPT Astra 6.3 assisted with drafting, revision and
internal verification.

\enlargethispage{2\baselineskip}


\begin{thebibliography}{99}
\setlength{\itemsep}{1pt}
\bibitem{AKZ24}
I.~Arzhantsev, S.~Kaliman and M.~Zaidenberg,
\emph{Varieties covered by affine spaces, uniformly rational varieties and their cones},
Adv. Math. \textbf{437} (2024), 109449.
\href{https://doi.org/10.1016/j.aim.2023.109449}{doi:10.1016/j.aim.2023.109449}.

\bibitem{Ban24}
J.~Banecki,
\emph{Retract rational varieties are uniformly retract rational},
\href{https://arxiv.org/abs/2411.17892}{arXiv:2411.17892} (2024).

\bibitem{BMP26}
V.~Benedetti, L.~Manivel and N.~Perrin,
\emph{Quantum cohomology and irrationality of Gushel--Mukai fourfolds},
\href{https://arxiv.org/abs/2603.17487v2}{arXiv:2603.17487v2} (2026).

\bibitem{BKK}
G.~Bini, G.~Kapustka and M.~Kapustka,
\emph{Symmetric locally free resolutions and rationality problems},
Commun. Contemp. Math. \textbf{25} (2023), no.~8, 2250033.
\href{https://doi.org/10.1142/S021919972250033X}{doi:10.1142/S021919972250033X}.

\bibitem{BB18}
C.~B\"{o}hning and H.-C.~Graf von Bothmer,
\href{https://doi.org/10.4171/CMH/431}{\emph{On stable rationality of some conic bundles
and moduli spaces of Prym curves}},
Comment. Math. Helv. \textbf{93} (2018), 133--155.

\bibitem{DIM}
O.~Debarre, A.~Iliev and L.~Manivel,
\href{https://doi.org/10.1017/CBO9781107416000.009}{\emph{Special prime Fano fourfolds of degree 10 and index 2}},
in \emph{Recent Advances in Algebraic Geometry}, Cambridge University Press,
Cambridge, 2015, 123--155.

\bibitem{DK18}
O.~Debarre and A.~Kuznetsov,
\href{https://doi.org/10.14231/AG-2018-002}{\emph{Gushel--Mukai varieties: classification and birationalities}},
Algebraic Geometry \textbf{5} (2018), 15--76.

\bibitem{For17}
F.~Forstneri\v{c},
\href{https://doi.org/10.1007/978-3-319-62914-8_6}{\emph{Surjective holomorphic maps onto Oka manifolds}},
in \emph{Complex and Symplectic Geometry}, Springer INdAM Ser.
\textbf{21}, Springer, Cham, 2017, 73--84.

\bibitem{Gro89}
M.~Gromov,
\emph{Oka's principle for holomorphic sections of elliptic bundles},
J. Amer. Math. Soc. \textbf{2} (1989), 851--897.
\href{https://doi.org/10.1090/S0894-0347-1989-1001851-9}{doi:10.1090/S0894-0347-1989-1001851-9}.

\bibitem{Guere}
J.~Gu\'er\'e,
\emph{Integral Hodge structures and atoms of fourfolds},
\href{https://arxiv.org/abs/2610.40811}{arXiv:2610.40811} (2026).

\bibitem{KZ24}
S.~Kaliman and M.~Zaidenberg,
\href{https://doi.org/10.1515/forum-2023-0016}{\emph{Gromov ellipticity and subellipticity}},
Forum Math. \textbf{36} (2024), 373--376.

\bibitem{KZ25}
S.~Kaliman and M.~Zaidenberg,
\emph{Algebraic Gromov's ellipticity of cubic hypersurfaces},
Proc. Steklov Inst. Math. \textbf{329} (2025), 79--87.
\href{https://doi.org/10.1134/S008154382560067X}{doi:10.1134/S008154382560067X}.

\bibitem{Kus22}
Y.~Kusakabe,
\emph{Surjective morphisms onto subelliptic varieties},
\href{https://arxiv.org/abs/2212.06412}{arXiv:2212.06412} (2022).

\bibitem{Wat11}
K.~Watanabe,
\emph{Lengths of chains of minimal rational curves on Fano manifolds},
J. Algebra \textbf{325} (2011), 163--176.
\href{https://doi.org/10.1016/j.jalgebra.2010.10.013}{doi:10.1016/j.jalgebra.2010.10.013}.

\bibitem{Zai25}
M.~Zaidenberg,
\href{https://doi.org/10.11650/tjm/241001}{\emph{Algebraic Gromov ellipticity: a brief survey}},
Taiwanese J. Math. \textbf{29} (2025), no. 6, 1681--1705.

\bibitem{Zai26}
M.~Zaidenberg,
\emph{Algebraic ellipticity of Fano threefolds with two conic bundle structures},
\href{https://arxiv.org/abs/2611.28681v2}{arXiv:2611.28681v2} (2026).
\end{thebibliography}
\end{document}